\documentclass[10pt,a4paper,reqno]{amsart}
\usepackage{amssymb, amsmath, amscd}
\usepackage[hypertexnames=false]{hyperref}
\usepackage[normalem]{ulem}
\usepackage{color}
\usepackage{setspace} 
\usepackage{tensor} 
\usepackage{calc}

\DeclareMathOperator{\h}{\rm hes}
\DeclareMathOperator{\diver}{\rm div}
\DeclareMathOperator{\Hes}{\rm Hes}
\DeclareMathOperator{\Ric}{\rm Ric}
\DeclareMathOperator{\tr}{\rm tr}
\DeclareMathOperator{\Id}{\rm Id}

\newcommand{\KN}{\mathbin{\bigcirc\mspace{-15mu}\wedge\mspace{3mu}}} 
\newcommand{\R}{\mathbb{R}}

\newcommand\restr[2]{{
  \left.\kern-\nulldelimiterspace 
  #1 
  \vphantom{\big|} 
  \right|_{#2} 
  }}

\makeatletter
\@namedef{subjclassname@2020}{%
	\textup{2020} Mathematics Subject Classification}
\makeatother

\newtheorem{theorem}{Theorem}[section]
\newtheorem{lemma}[theorem]{Lemma}

\newtheorem{corollary}[theorem]{Corollary}

\theoremstyle{definition}
\newtheorem{definition}[theorem]{Definition}
\newtheorem{example}[theorem]{Example}

\theoremstyle{remark}
\newtheorem{remark}[theorem]{Remark}

\begin{document}

\title[Homogeneous generalized quasi-Einstein manifolds]{A note on homogeneous generalized quasi-Einstein manifolds}
\author{M. Brozos-V\'azquez, A.C. Ferreira, D. Gonz\'alez-del R\'io, D. Moj\'on-\'Alvarez}

\address{MBV and DGR: CITMAga, 15782 Santiago de Compostela, Spain\newline \hspace*{\parindent+\widthof{MBV and DGR: }} Universidade da Coru\~na, Campus Industrial de Ferrol, Department of Mathematics, 15403 Ferrol,  Spain}
\email{miguel.brozos.vazquez@udc.gal; diego.gonzalez.delrio@udc.es}

\address{ACF: Centro de Matem\'atica, Universidade do Minho, Campus de Gualtar,  4710-057 Braga, Portugal
}
\email{anaferreira@math.uminho.pt}

\address{DMA: CITMAga, 15782 Santiago de Compostela, Spain \newline \hspace*{\parindent+\widthof{DMA: }} Department of Mathematics, Universidade de Santiago de Compostela,
15782 Santiago de Compostela, Spain}
\email{diego.mojon.alvarez@usc.es}

\subjclass[2020]{53C21, 
53B20, 
53C24, 
53C25,
53C30}
\date{}
\keywords{Generalized quasi-Einstein, weighted Einstein metrics, smooth metric measure spaces, homogeneous manifolds, weighted space forms.}

\begin{abstract} 
We show that homogeneous generalized quasi-Einstein manifolds are either weighted space forms or one-dimensional extensions of algebraic Ricci solitons. 
\end{abstract}

\maketitle

\section{Introduction}
A (connected) Riemannian manifold $(M,g)$ of dimension $n\geq 3$, endowed with a smooth measure $e^{-f}\mathrm{dvol}_g$, where $\mathrm{dvol}_g$ is the standard Riemannian volume element, is called a {\it smooth metric measure space} (SMMS for short). As a consequence of the introduction of a smooth {\it density function} $f$, many geometric notions from Riemannian geometry have natural {\it weighted} analogues that include information on both the curvature of the manifold and its density.

Among these {\it weighted invariants}, perhaps the most well-known one is the {\it $m$-Bakry-\'Emery Ricci tensor},
\begin{equation}\label{eq:Bakry-Emery-Ricci}
    \rho_f^m=\rho+\Hes_f-\frac{1}{m}df\otimes df,
\end{equation}
where $m>0$ and $\rho$ denotes the $(0,2)$-Ricci tensor of $(M,g)$ (we will use $\Ric$ for the $(1,1)$-Ricci operator) 
and $\Hes_f$ stands for the Hessian tensor of the density (with associated endomorphism $\h_f$). This invariant was introduced in \cite{Bakry-Emery} in relation to diffusion processes, but has also arisen naturally in numerous other contexts, including the construction of special warped products \cite{Kim-Shin}, the Ricci flow \cite{Perelman}, and Yamabe-type problems \cite{Case2}.

In this work, we are interested in the different Einstein-type structures which arise from the Bakry-\'Emery Ricci tensor in the homogeneous context. In standard Riemannian geometry, we say that a manifold $(M,g)$ is {\it Einstein} if $\rho=\lambda g$ and this forces $\lambda=\frac{\tau}n$, where $\tau$ denotes the scalar curvature, to be a constant. In the weighted setting, a natural generalization of this condition is obtained by asking the Bakry-\'Emery Ricci tensor to be a multiple of the metric:
\begin{equation}\label{eq:GqE}
\rho_f^m=\lambda g.
\end{equation}
Unlike in the case of Einstein manifolds, $\lambda$ does not need to be constant; the manifold is known as {\it quasi-Einstein} (qE for short) if $\lambda\in\mathbb{R}$ and {\it generalized quasi-Einstein} (GqE for short) if $\lambda\in\mathcal{C}^\infty(M)$. In order to distinguish both cases, if $(M,g,f,m)$ is GqE, but not qE, we will say that it is {\it proper GqE}. Henceforth, we will only consider qE and GqE structures with $f$ non-constant, which we refer to as {\it non-trivial}.

These two structures have been extensively studied.
 Every Einstein warped product induces a quasi-Einstein structure and, conversely, for integer  $m>1$, every quasi-Einstein metric gives rise to an Einstein warped product with a suitable fiber \cite{Kim-Shin}. In the homogeneous context and for $m>1$, it was shown in \cite{Lafuente-Warped} and \cite{He-Petersen-Wylie}, respectively, that quasi-Einstein metrics are one-dimensional extensions of expanding algebraic Ricci solitons and, conversely, that every expanding  algebraic Ricci soliton admits a quasi-Einstein one-dimensional extension. For generalized quasi-Einstein manifolds, conclusive results were obtained in \cite{HuLiZhai2017}, showing that all homogeneous proper generalized quasi-Einstein manifolds are Einstein if $m\neq 1$. Remarkably, the value of $m$ plays an important role in those works. Although determining results for these structures have already been obtained, we aim to clarify the global picture of homogeneous GqE manifolds by showing that the value of $m$  does not influence their admissible geometries.

There is a natural intermediate condition between quasi-Einstein and generalized quasi-Einstein structures, in the following sense: Case defined the notion of {\it weighted Einstein} smooth metric measure spaces  (see \cite{Case1}) by setting
\[
P^m_f=\lambda g,
\]
where $P^m_f$ is the weighted Schouten tensor  and $\lambda\in\mathbb{R}$. For weighted Einstein structures, there exists a scale parameter $\kappa$ whose vanishing implies that the structure is actually qE, whereas non-vanishing values of the scale correspond to certain proper GqE manifolds (see Section~\ref{sec:prelim} for details). Therefore, weighted Einstein manifolds generalize qE structures and are generalized by GqE manifolds.

Throughout this note, a GqE structure $(M,g,f,m)$ is called homogeneous if its underlying Riemannian manifold $(M,g)$ is homogeneous. Our purpose is twofold: On the one hand, to complete the classification of homogeneous generalized quasi-Einstein manifolds for any positive value of $m$ and, on the other hand, to highlight the role of weighted space forms  (see Section~\ref{sec:prelim}) as the only homogeneous proper generalized quasi-Einstein manifolds. Thus, the following result improves upon the classification in \cite[Theorem 7.1]{Petersen} for positive densities by narrowing it down to two specific families and extending it to all values of $m>0$. 

\begin{theorem}\label{th:main}
Let $(M,g,f,m)$ be a homogeneous generalized quasi-Einstein structure, i.e. $\rho^m_f=\lambda g$. Then either
\begin{enumerate}
    \item there exists $\mu\in\mathbb{R}$ such that $(M,g,f,m,\mu)$ is a weighted space form; or
    \item $(M,g)$ is a one-dimensional extension of an algebraic Ricci soliton.
\end{enumerate}
\end{theorem}

Notice that if the GqE manifold is proper, then it lies in case (1) of Theorem~\ref{th:main} and corresponds to one of the weighted space forms described in Examples \ref{ex:WSF1}, \ref{ex:WSF2}, \ref{ex:WSF3} or the hyperbolic specialization of Example~\ref{ex:WSF4}. However, if the structure is qE, it can lie in cases (1) or (2). Case (1) only admits qE structures for $\lambda<0$, that is, if the underlying manifold is the hyperbolic space (see Section~\ref{sec:prelim} for details). 

The paper is organized as follows. Section~\ref{sec:prelim} is devoted to introducing the necessary preliminaries on smooth metric measure spaces and recalling known results on generalized quasi-Einstein manifolds. In Section~\ref{sect:technical_lemmas}, we analyze direct products and one-dimensional extensions in more detail, and we leave the proof of the main theorem to Section~\ref{sect:proofs}.  We conclude by applying Theorem~\ref{th:main} to give a short proof of the classification of three-dimensional homogeneous GqE manifolds for all $m>0$.

\section{Preliminaries}\label{sec:prelim}

\subsection{Weighted geometry in SMMSs}

Henceforth, we will use the definitions coined by Case \cite{Case1,Case2}. Within this framework, smooth metric measure spaces are 5-tuples $(M^n,g,f,m,\mu)$, where $m\in \mathbb{R}^+$ and $\mu \in \mathbb{R}$ are auxiliary parameters, and we will only consider {\it non-trivial} SMMSs, i.e., those with $f$ non-constant. The change of variable $v=e^{-\frac fm}$ is often performed in order to  write the measure as $v^m \mathrm{dvol}_g$ and simplify some expressions. 
The parameter $m$ indicates that we are considering $(M,g, v^m\mathrm{dvol}_g)$ as an $(m+n)$-dimensional metric-measure space. In practice, this means that we define curvature-related weighted invariants as restrictions of standard Riemannian invariants of the formal warped product
\begin{equation}\label{eq:formal-warped}
   M^n\times_v F^m(\mu)=(M^n\times F^m(\mu),g\oplus v^2q(\mu)), 
\end{equation}
where $F^m(\mu)=(F,q(\mu))$ is an $m$-dimensional space form of sectional curvature $\mu$. Note that when $m=1$, $F$ does not have sectional curvature, so the value of $\mu$ becomes irrelevant. Therefore, any results in which we fix a value of $\mu$ also apply to the case $m=1$, with one less degree of freedom, and SMMSs with $m=1$ can be denoted by a 4-tuple $(M,g,f,1)$. We say that two SMMSs $(M_1,g_1, f_1,m_1,\mu_1)$ and $(M_2,g_2, f_2,m_2,\mu_2)$ are {\it isometric} if there is a Riemannian isometry $\psi:(M_1,g_1)\rightarrow(M_2,g_2)$ such that $f_1=f_2\circ \psi$, and moreover $m_1=m_2$ and $\mu_1=\mu_2$ when their common value of $m$ differs from 1. 

Under this construction, the volume element of \eqref{eq:formal-warped} is $(v^m\,\mathrm{dvol}_g)\,\mathrm{dvol}_{q(\mu)}$, so the factor $v^m\,\mathrm{dvol}_g$ is precisely the weighted measure on $M$, and the restriction of its Ricci tensor to vectors tangent to $M$ corresponds to the Bakry-\'Emery Ricci tensor \eqref{eq:Bakry-Emery-Ricci}. Following this pattern,  the {\it weighted scalar curvature} is defined by
\begin{equation}\label{eq:weighted-scalar-curvature}
    \tau_f^m=\tau+2\Delta f-\frac{m+1}{m}\|\nabla f\|^2+m(m-1)\mu e^{\frac{2f}{m}},
\end{equation}
where $\tau$ is the scalar curvature of the metric and $\Delta f$ is the Laplacian of the density. This object is the scalar curvature of \eqref{eq:formal-warped}. Similarly, the {\it weighted Schouten tensor} and {\it scalar} are defined as
\begin{equation}\label{eq:weighted-Schouten}
    P_f^m=\frac{1}{m+n-2}(\rho_f^m-J_f^mg), \qquad J_f^m=\frac{1}{2(m+n-1)}\tau_f^m.
\end{equation}
Thus, {\it weighted Einstein} manifolds are defined as those for which there exists a constant $\lambda \in \mathbb{R}$ such that 
\begin{equation}\label{eq:WE}
P_f^m=\lambda g.
\end{equation}
Note that the analogous definition in the standard Riemannian context, i.e., setting the Schouten tensor $ P=\frac{1}{n-2}(\rho-Jg)$, where $J=\frac{\tau}{2(n-1)}$,
to be a multiple of the metric, is equivalent to the standard definition of an Einstein manifold, where $\rho=\lambda g$. However, this equivalence is not preserved between the quasi-Einstein ($\rho_f^m=\lambda g$) and weighted Einstein ($P_f^m=\lambda g$) conditions. Indeed, the latter generalizes the former, as the following result shows.

\begin{lemma}[{\cite[Lemma~3.8 and Remark~3.11]{Case1}}]\label{le:Case-scale}
    Let $(M^n,g,f,m,\mu)$ be an SMMS such that $P_f^m=\lambda g$ for some $\lambda\in\mathbb{R}$. Then, there exists a unique constant $\kappa\in \mathbb{R}$ such that 
    \[
        J_f^m=(m+n)\lambda-m\kappa e^{\frac{f}{m}}.
    \]
    Moreover, if $(M^n,g,f,m,\mu)$ is weighted Einstein with $\kappa=0$, then $(M^n,g,f,m)$ is quasi-Einstein. Conversely, if a quadruple $(M^n,g,f,m)$ is quasi-Einstein, that is, $\rho^m_f= \alpha g$ for some $\alpha \in \R$, there exists an appropriate constant $\mu\in \mathbb{R}$ for which $(M^n,g,f,m,\mu)$ is weighted Einstein with $\kappa=0$. When $m=1$, the converse holds precisely when $\Delta f - \|\nabla f\| ^2=\alpha $,
in which case $\mu$ is arbitrary.
\end{lemma}

Nevertheless, weighted Einstein manifolds are not an {\it ad hoc} generalization of the quasi-Einstein equation, since they also arise as critical points of certain weighted scalar curvature functionals, and are key pieces in the discussion of the weighted Yamabe problem and the properties of the weighted $\sigma_k$-curvatures \cite{Case1,Case2}.

The weighted Weyl tensor is defined by $W_f^m=R-P_f^m\KN g$, where $\KN$
denotes the Kulkarni-Nomizu product. An SMMS is said to be \emph{locally conformally flat} in the weighted sense if $W_f^m=0$.

\subsection{Change of variable}
In the weighted context, the change of variable 
$v=e^{-\frac{f}{m}}$ is often applied to simplify the previous expressions. Thus, the Bakry-\'Emery Ricci tensor becomes
$\rho^m_f=\rho-\frac{m}{v}\Hes_v$, so the
GqE equation is given by
\begin{equation}\label{eq:GqEv}
\Hes_v=\frac{v}{m}\left(\rho-\lambda g\right).
\end{equation}
Moreover, the weighted scalar curvature reads
\begin{equation}\label{eq:tauweightedv}
\tau^m_f=\tau-2m\frac{\Delta v}v+m(m-1)\frac{1}{v^2}(\mu-\|\nabla v\|^2).
\end{equation}


\subsection{Weighted space forms}\label{sec:wsf}
Some of the most notable examples of weighted Einstein manifolds are those realized on the three model spaces (spheres, Euclidean spaces and hyperbolic spaces). The resulting SMMSs, which we call the {\it weighted space forms}, play a key role in Theorem~\ref{th:main} (see also \cite{Brozos-Garcia-Mojon-JDE,Brozos-Mojon-JMPA} for further examples of their importance in rigidity results for SMMSs). We present their construction below. Note that, for $m=1$, the corresponding examples are also weighted Einstein without the need to fix a value of $\mu$.

\begin{example}[$m$-weighted $n$-sphere]\label{ex:WSF1}
Let $(\mathbb{S}^n(2\lambda),g_\mathbb{S}^{2\lambda})$ be the $n$-sphere of constant sectional curvature $2\lambda>0$, with the standard round metric
\[
    g_\mathbb{S}^{2\lambda}=dt^2+(2\lambda)^{-1}\sin^2 (t\sqrt{2\lambda})g_{\mathbb{S}^{n-1}},\quad t\in \left(0,\frac{\pi}{\sqrt{2\lambda}}\right),
\]
where $t$ denotes the geodesic distance from the north pole $N$. Take the positive density $v(t)=A+B\cos (\sqrt{2\lambda}t)$, for $A\in\mathbb{R}^+$ and  $B\in\mathbb{R}^\ast$, such that $A>|B|$, and define by continuity $v(N)=A+B$ and $v(-N)=A-B$. For $\mu=2\lambda(B^2-A^2)$, the SMMS $(\mathbb{S}^n(2\lambda),g_\mathbb{S}^{2\lambda},f_m,m,\mu)$, with $f_m=-m\log v$, is weighted Einstein with $P_f^m=\lambda g$ and scale $\kappa=2\lambda A>0$.
\end{example}

\begin{example}[$m$-weighted $n$-Euclidean space]\label{ex:WSF2}
    Let $(\mathbb{R}^n,g_\mathbb{E})$ be the standard Euclidean space, expressed in spherical coordinates as 
    \[
        g_\mathbb{E}=dt^2+t^2g_{\mathbb{S}^{n-1}},\quad t\in (0,\infty),
    \]
    extending smoothly to $t=0$. Take the positive density $v(t)=A+Bt^2$, with $A\in\mathbb{R}^+$ and $B\in(0,\infty)$, and let $\mu=-4AB$. Then, $(\mathbb{R}^n,g_\mathbb{E},f_m,m,\mu)$ is weighted Einstein with $P_f^m=0$ and scale $\kappa=2B\geq 0$.
\end{example}

\begin{example}[$m$-weighted $n$-hyperbolic space]\label{ex:WSF3}
Let $(\mathbb{H}^n(2\lambda),g_\mathbb{H}^{2\lambda})$ be the hyperbolic space of dimension $n$ and constant sectional curvature $2\lambda<0$, with the metric 
\[
    g_\mathbb{H}^{2\lambda}=dt^2+(-2\lambda)^{-1}\sinh^2(t\sqrt{-2\lambda})g_{\mathbb{S}^{n-1}},\quad t\in (0,\infty),
\]
extending smoothly to $t=0$. Take the positive density $v(t)=A+B\cosh(t\sqrt{-2\lambda})$ with $B\in (0,\infty)$ and $A\in\mathbb{R}$ such that $A>-B$.  Moreover, fix $\mu=2\lambda(B^2-A^2)$. Then the SMMSs $(\mathbb{H}^n(2\lambda),g_\mathbb{H}^{2\lambda},f_m,m,\mu)$ are weighted Einstein with $P_f^m=\lambda g$ and scale $\kappa=2\lambda A$. To avoid confusion with a similar space discussed in Example~\ref{ex:WSF4}, we will   refer to this SMMS as the {\it cosine $m$-weighted $n$-hyperbolic space}.
\end{example}

Since the three SMMSs above are realized on spaces of constant sectional curvature $2\lambda$, they are also Einstein in the standard sense, with $\rho=2(n-1)\lambda g$. The following is an additional  family of examples which plays a key part in the subsequent analysis (see Section~\ref{sect:proofs}).

\begin{example}\label{ex:WSF4}
    Take the  SMMSs $(M,g,f,m,\mu)$ with the following properties:
    \begin{itemize}
        \item $(M,g)$ is the warped product $I\times_\varphi N=(I\times N, dt^2\oplus \varphi^2 g_N)$, where $I$ is an open interval, $\varphi(t)=Ae^{t\sqrt{-2\lambda}}$, with $A>0$, and $(N,g_N)$ is Ricci-flat.
        
        \item The density is $f(t)=-m\log\left(Be^{t\sqrt{-2\lambda}}+\frac{\kappa}{2\lambda}\right) $, where $\lambda <0$, $B> 0$ and $\kappa\leq 0$.
        
        \item  The auxiliary curvature parameter is $\mu=-\frac{\kappa^2}{2\lambda}\geq 0$.
        
    \end{itemize}
    The resulting SMMSs are weighted Einstein for $P_f^m=\lambda g$. Moreover, $(M,g)$ is Einstein with $\rho=2(n-1)\lambda g$. In contrast to the three weighted space forms above, these manifolds are not necessarily of constant sectional curvature if $n\geq 5$, and neither are they generally simply connected, since these two properties depend on those of the fiber $N$, which is only stated to be Ricci-flat.

    Nevertheless, a notable particular case arises from taking $I=\mathbb{R}$ and $N=\mathbb{R}^{n-1}$. This choice results in the manifold $(M,g)$ having constant sectional curvature $2\lambda$, which means that it is isometric to the hyperbolic space $(\mathbb{H}^n(2\lambda),g_\mathbb{H}^{2\lambda})$.
    Note that, although the underlying Riemannian manifolds are the same, this SMMS is not isometric to the $m$-weighted $n$-hyperbolic space in Example~\ref{ex:WSF3}. Indeed, the density function of Example~\ref{ex:WSF3} presents a critical point, while the one in this example does not have any. In order to avoid confusion, we will henceforth refer to this example as the {\it exponential $m$-weighted $n$-hyperbolic space}.
\end{example}

Since the $m$-weighted $n$-sphere, the $m$-weighted $n$-Euclidean space, and the cosine and exponential $m$-weighted $n$-hyperbolic spaces have analogous properties to the usual space forms but in a weighted sense, that is, they are weighted Einstein and   weighted locally conformally flat, we refer to them as the {\it weighted space forms}.

\begin{remark}
   In Examples~\ref{ex:WSF1}--\ref{ex:WSF4}, the only non-trivial SMMSs that can be quasi-Einstein ($\kappa=0$) are the cosine $m$-weighted $n$-hyperbolic space from Example~\ref{ex:WSF3}  and the warped product structures in Example~\ref{ex:WSF4}. This is consistent with the rigidity results from \cite{Case-Wei-qE} concerning manifolds which are simultaneously Einstein and quasi-Einstein.
\end{remark}

\subsection{Homogeneous generalized quasi-Einstein manifolds}
First, we recall some known results from the literature concerning homogeneous generalized quasi-Einstein manifolds. The following theorem was proven by Hu, Li and Zhai in a more general setting than that of homogeneous spaces. Although they assume that $m$ is a positive integer, their proof
applies verbatim to all real $m>0$, with the same Codazzi hypothesis on the
Ricci tensor when $m=1$.

\begin{theorem} [{\cite[Theorem 1.2]{HuLiZhai2017}}]\label{th:Hu-Li-Zhai}
Let $(M,g)$ be a proper generalized quasi-Einstein manifold whose Ricci tensor has constant eigenvalues. If either
\begin{enumerate}
    \item $m\neq 1$, or
    \item $m=1$ and the Ricci tensor is Codazzi, 
\end{enumerate}
then $(M,g)$ is Einstein.
\end{theorem}

In \cite{Petersen}, Petersen and Wylie considered equations of the form
\begin{equation}\label{eq:Einstein-type-PW}
\Hes_w=w q
\end{equation}
where $q$ is a symmetric tensor that is invariant  under the isometry group. Notice that the quasi-Einstein equation is precisely of this form, as it partially motivated their work. Following the notation in \cite{Petersen}, denote by $W$ the set of solutions $w$ of the equation. The generalized quasi-Einstein equation corresponds to the trace-free version of \eqref{eq:Einstein-type-PW}, whose set of solutions is denoted by $\overset{\circ}{W}$. We shall use the following part of \cite[Theorem~6.6]{Petersen}.

\begin{theorem} [\cite{Petersen}]\label{th:Petersen-loc-conf-flat}
    Let $(M,g)$ be a homogeneous manifold such that there is a non-constant function in $\overset{\circ}{W}(q)$. If $(M,g)$ is not locally conformally flat, then $\overset{\circ}{W}(q)=W(q')$ where $q'=q-\alpha g$ for some $\alpha\in\mathbb{R}$.
\end{theorem}


\subsection{One-dimensional extensions and algebraic Ricci solitons}\label{subsec:one-dim-ext}
We briefly recall these notions, following \cite[Section~2]{He-Petersen-Wylie} (see also \cite[Section~2]{Lafuente-Warped}). Let $(N,g_N)$ be an $H$-homogeneous space, 
 so that $N=H/K$, where $K$ is the compact isotropy subgroup of a point $x\in N$. Let $\mathfrak{h}$ and $\mathfrak{k}$ be the Lie algebras of $H$ and $K$, fix an $\operatorname{Ad}(K)$-invariant decomposition $\mathfrak{h}=\mathfrak{k}\oplus\mathfrak{p}$, and let $\operatorname{pr}\colon\mathfrak{h}\to\mathfrak{p}$ be the corresponding projection. 

Under the usual identification $\mathfrak{p} \simeq T_xN$, $H$-invariant metrics on $N$ correspond to $\operatorname{Ad}(K)$-invariant inner products on $\mathfrak{p}$, and the Ricci operator of $(N,g_N)$ at $x$ is a symmetric endomorphism $\Ric_N$ of $\mathfrak{p}$.

A \emph{derivation} of $\mathfrak{h}$ is a linear map $D\colon\mathfrak{h}\to\mathfrak{h}$ such that $D[X,Y]=[DX,Y]+[X,DY]$ for all $X,Y\in\mathfrak{h}$. The derivations of $\mathfrak{h}$ form the Lie algebra $\operatorname{Der}(\mathfrak{h})$ of the automorphism group of $\mathfrak{h}$.

\begin{definition}\label{def:algebraic-soliton}
A homogeneous Ricci soliton $(N,g_N)$ is \emph{algebraic} if
\[
\Ric_N=c\Id+\operatorname{pr}\circ \restr{D}{\mathfrak{p}}
\]
for some $c\in\mathbb{R}$ and some $D\in\operatorname{Der}(\mathfrak{h})$ with $D(\mathfrak{k})\subset\mathfrak{k}$.
\end{definition}

Now, fix $\alpha \in \R$ and $D\in \operatorname{Der}(\mathfrak{h}$) such that there exists a one-parameter subgroup $\Phi_t$ of automorphisms of $H$ with differential $e^{t\alpha D}$ at the identity and $\Phi_t(K)=K$, for all $t\in\R$.
Consider the Lie algebra $\mathfrak{g}=\mathfrak{h}\oplus\mathbb{R}\xi$, where  $[\xi,X]=\alpha D(X)$ for all $X\in\mathfrak{h}$.

Let $G$ be the semi-direct product $\R\ltimes_\Phi H$. Then $H$ is a codimension-one normal subgroup of $G$. Since $\Phi_t(K)=K$, the class of $\xi \in \mathfrak{g}/\mathfrak{k}$ is fixed by $K$. Since $K$ is compact, we may choose an $\operatorname{Ad}(K)$-fixed representative of this class, again denoted by $\xi$, and denote the corresponding derivation by $\alpha D$. With this choice, conjugation by $\mathrm{exp}(t\xi)$ fixes $K$ pointwise (in particular, $\alpha D(\mathfrak{k})=0$). 

Given the $\operatorname{Ad}(K)$-invariant decomposition $\mathfrak{h}=\mathfrak{k}\oplus\mathfrak{p}$, we have the corresponding $\operatorname{Ad}(K)$-invariant decomposition $\mathfrak{g}=\mathfrak{k}\oplus\mathfrak{q}$, where $\mathfrak{q}=\mathfrak{p}\oplus\mathbb{R}\xi$, and we identify $G$-invariant metrics with the restriction of $\operatorname{Ad}(K)$-invariant inner products on $\mathfrak{g}$ to $\mathfrak{q}$.

\begin{definition}[{\cite[Definition~2.5]{He-Petersen-Wylie}}]\label{def:one-dim-ext}
The \emph{one-dimensional extension} of $(N,g_N)$ by $D$ and $\alpha$ is the $G$-homogeneous space $(M=G/K,g)$, where $g$ is the $G$-invariant metric given at $o=eK$ by the $\operatorname{Ad}(K)$-invariant inner product on $\mathfrak{q}$ determined by
\[
g|_{\mathfrak{p}\times\mathfrak{p}}=g_N(x),\qquad g(\xi,\mathfrak{p})=0,\qquad g(\xi,\xi)=1.
\]
\end{definition}

The $H$-orbit of $o$ is a hypersurface isometric to $(N,g_N)$ with unit normal at $o$ represented by $\xi$, and $M$ is diffeomorphic to $\mathbb{R}\times N$. More precisely, $g=dr^2+g_r$, where $r$ is the signed distance to $H\cdot o$, whose level sets are the $H$-orbits. Since $H$ is the kernel of the projection $G\to\mathbb{R}$, $(M,g)$ is also a one-dimensional extension in the sense of \cite[Definition 1.4]{Petersen}. 

Finally, if $S$ and $A$ denote the symmetric and skew-symmetric parts of $\operatorname{pr}\circ D|_{\mathfrak{p}}$ with respect to $g_N$, the shape operator of $H\cdot o$ is $T=-\alpha S$, and the Ricci tensor of $(M,g)$ is determined by $\Ric_N$, $S$, $A$ and $\alpha$ \cite[Proposition~2.7 and Lemma~2.9]{He-Petersen-Wylie}.


\section{Technical lemmas}\label{sect:technical_lemmas}
Throughout this section we establish the technical results needed for the proof of Theorem~\ref{th:main}. We first analyze generalized quasi-Einstein manifolds that split as a direct product, and then extend a previous result of He, Petersen and Wylie for one-dimensional extensions to any $m>0$.

\subsection{ GqE manifolds realized on direct products}\label{subsec:direct-products}

Many of the structures which arise when considering homogeneous GqE manifolds turn out to be  realized on product manifolds. Therefore, it will be useful to determine some of the geometric features of such spaces, without imposing homogeneity.

\begin{lemma}\label{le:direct-product-split}
 Let $(B\times F,g_B\oplus g_F,f,m)$ be a generalized quasi-Einstein direct product manifold. Then, the function $v=e^{-\frac fm}$ splits as $v=v_B+v_F$, where $v_B$ and $v_F$ are defined on $B$ and $F$, respectively.
\end{lemma}
\begin{proof}
     For two vector fields $X\in \mathfrak{X}(B)$ and  $U\in \mathfrak{X}(F)$, Equation~\eqref{eq:GqEv} reads
     \[
        0=\Hes_v(X,U)=XU(v)-(\nabla_X U)(v)=XU(v).
    \]
Now, fixing local coordinates $(x_1,\ldots,x_r)$ in $B$ and $(y_1,\ldots,y_s)$ in $F$ and choosing $X$ and $U$ as the corresponding coordinate vector fields, it follows that $v$ separates the variables of both factors, i.e., $v=v_B(x)+v_F(y)$.
\end{proof}

Note that in the above lemma, if either $v_B$ or $v_F$ is constant, we can absorb it into the function on the other factor and set this constant equal to zero. Therefore, we need to analyze two cases:  firstly, the one where both functions are non-constant, and secondly, the one where one of them vanishes.

\begin{lemma}\label{le:direct-product-nonconstant}
    Let $(B\times F,g_B\oplus g_F,f=-m\log (v_B+v_F),m)$ be a generalized quasi-Einstein direct product. Then:
    \begin{enumerate}
            \item If $v_B$ vanishes, then $B$ is Einstein and $F$ is quasi-Einstein for the same constant (analogously if $v_F$ vanishes). 
        \item If $v_B$ and $v_F$ are non-constant, then $B$ and $F$ are Ricci-flat.
    \end{enumerate}
\end{lemma}
\begin{proof}
First, for $X,Y\in \mathfrak{X}(B)$, Equation~\eqref{eq:GqEv} gives
\begin{equation}\label{eq:HesvB}
    m\Hes_{v_B}(X,Y)=(v_B+v_F)\rho_B(X,Y)-(v_B+v_F)\lambda\, g_B(X,Y),
\end{equation}
while for $U,V\in \mathfrak X(F)$  it reads
\[
   m\Hes_{v_F}(U,V)=(v_B+v_F)\rho_F(U,V)-(v_B+v_F)\lambda\, g_F(U,V).
\]
Therefore, if $v_B$ vanishes, since $v_F>0$, these equations become
\[
  \rho_B=\lambda g_B, \qquad   \rho_F-m(v_F)^{-1}\Hes_{v_F}=\lambda g_F.
\]
The first equation shows that $\lambda$ only depends on $B$, and the second one that it only depends on $F$. Hence $\lambda$ is a constant. Thus $(B,g_B)$ is Einstein and $(F,g_F,f,m)$ is quasi-Einstein, both for the same constant $\lambda$. This proves (1).

Now, assume that $v_B$ and $v_F$ are non-constant. The trace-free part of \eqref{eq:HesvB} with respect to $g_B$ is $m\mathring{\Hes}_{v_B}=(v_B+v_F)\,\mathring{\rho}_B$. Since $v_F$ is non-constant and the remaining terms do not depend on $F$, we get $\mathring{\rho}_B=0$ and $\mathring{\Hes}_{v_B}=0$, i.e.,
\[
\rho_B=\frac{\tau_B}{n_B}\,g_B, \text{ and } \Hes_{v_B}=\frac{\Delta v_B}{n_B}\,g_B;
\]
analogously, $\rho_F=\frac{\tau_F}{n_F}\,g_F$ and $\Hes_{v_F}=\frac{\Delta v_F}{n_F}\,g_F$, where $n_B=\dim B$ and $n_F=\dim F$. Tracing the GqE equation~\eqref{eq:GqEv} on each factor separately, we get
\begin{equation}\label{eq:vlambda-product}
v\lambda=v\,\frac{\tau_B}{n_B}-m\,\frac{\Delta v_B}{n_B}=v\,\frac{\tau_F}{n_F}-m\,\frac{\Delta v_F}{n_F},
\end{equation}
from where
\[
(v_B+v_F)\left(\frac{\tau_B}{n_B}-\frac{\tau_F}{n_F}\right)=m\left(\frac{\Delta v_B}{n_B}-\frac{\Delta v_F}{n_F}\right).
\]
Take $X\in\mathfrak{X}(B)$ and $U\in\mathfrak{X}(F)$ and differentiate with respect to both vector fields. Then  $X\big(\frac{\tau_B}{n_B}\big)\,U(v_F)=X(v_B)\,U\big(\frac{\tau_F}{n_F}\big)$, that is, $d\big(\frac{\tau_B}{n_B}\big)\otimes dv_F=dv_B\otimes d\big(\frac{\tau_F}{n_F}\big)$. Since neither $dv_B$ nor $dv_F$ vanishes identically, there exists $c\in \mathbb{R}$ such that $d\left(\frac{\tau_B}{n_B}\right)=c\,dv_B$ and $d\left(\frac{\tau_F}{n_F}\right)=c\,dv_F$. Hence
\[
\frac{\tau_B}{n_B}=c v_B+c_B,\qquad \frac{\tau_F}{n_F}=c v_F+c_F
\]
for some $c_B,c_F\in\mathbb{R}$. Inserting these expressions into \eqref{eq:vlambda-product} and separating the terms defined on $F$ and $B$ then yields
\begin{equation}\label{eq:Delta-vB-vF}
\frac{m}{n_B}\Delta v_B=c v_B^2+(c_B-c_F)v_B-k,\qquad \frac{m}{n_F}\Delta v_F=cv_F^2+(c_F-c_B)v_F-k,
\end{equation}
for some $k\in\mathbb{R}$. 

On the other hand, since $\Hes_{v_B}=\frac{\Delta v_B}{n_B}\,g_B$ and $\rho_B=\frac{\tau_B}{n_B}\,g_B$, the Bochner formula $\diver_B\Hes_{v_B}=d(\Delta v_B)+\rho_B(\nabla v_B,-)$ yields
\[
(n_B-1)\,d(\Delta v_B)=-\tau_B\,dv_B=-n_B(c v_B+c_B)dv_B.
\]
Now, from \eqref{eq:Delta-vB-vF}, $d(\Delta v_B)=\frac{n_B}{m}\left(2cv_B+c_B-c_F\right) dv_B$. Combining both expressions of the Laplacian we get 
\[
-m (c v_B+c_B)=(n_B-1)\left(2cv_B+c_B-c_F\right),
\]
from where $-mc=2(n_B-1)c$ shows that, necessarily, $c=0$ since $m>0$.
Also, simplifying we obtain $(m+n_B-1)\,c_B=(n_B-1)\,c_F$. The same argument on $F$ shows $(m+n_F-1)\,c_F=(n_F-1)\,c_B$. This is a homogeneous system of linear equations in $c_B,c_F$ whose determinant is $m(m+n-2)>0$, so $c_B=c_F=0$. Thus $\tau_B=\tau_F=0$, and $(B,g_B)$ and $(F,g_F)$ are Ricci-flat.
\end{proof}


\subsection{One-dimensional extensions and quasi-Einstein manifolds}

Homogeneous qE spaces have been extensively studied in the literature (see, for example, \cite{He-Petersen-Wylie, Lafuente-Warped, Petersen}), particularly in terms of their relationship to algebraic Ricci solitons through the one-dimensional extension construction of Section~\ref{subsec:one-dim-ext}.

Indeed, Lafuente \cite{Lafuente-Warped} showed, building on \cite[Theorem~5.1]{He-Petersen-Wylie}, that a homogeneous quasi-Einstein manifold is a one-dimensional extension of an algebraic Ricci soliton. This result is quoted for $m>1$ in \cite[Theorem~7.1]{Petersen}, and the proof of \cite[Theorem~5.1]{He-Petersen-Wylie} uses $m\neq 1$ (see \cite[Remark~4.3]{He-Petersen-Wylie}). The following lemma shows that the result holds for every $m>0$ in the case which is relevant to us.

\begin{lemma}\label{le:HPW-all-m}
Let $(M,g)$ be a homogeneous manifold which is not Einstein.
Fix $m>0$ and $\lambda \in \R$, and let $v$ be a positive non-constant function in
\[
W=\left\{w\in \mathcal{C}^\infty(M)\colon \Hes_w = \frac{w}m(\rho-\lambda g)\right\}
\]
such that, for every isometry $\varphi$ of $(M,g)$, $v\circ\varphi=c_\varphi v$ for some $c_\varphi>0$. Then $\lambda<0$ and $(M,g)$ admits a presentation as a one-dimensional extension of an algebraic Ricci soliton $N$ in the sense of Section~\ref{subsec:one-dim-ext}. Moreover, if $r$ denotes the global signed distance to $N$, then
\[
v(r,x)=Ce^{Lr},\qquad\text{for some } C>0, \, L\neq0.
\]
\end{lemma}
\begin{proof}
Write $M=G/K$, where $G=\operatorname{Isom}(M,g)$ and $K$ is the isotropy
subgroup at $o$. By \cite[Lemma~2.4(2)]{Petersen}, $G=\mathbb{R}\ltimes H$,
where $H=\{\varphi\in G\mid v\circ\varphi=v\}$. Thus
$M=(\mathbb{R}\ltimes H)/K$ is a one-dimensional extension of
$N=H\cdot o\simeq H/K$, and $v=Ce^{Lr}$, where $r$ is the signed
distance to $N$.

    Moreover, the unit vector $\xi$ from the construction of the extension  Section \ref{subsec:one-dim-ext} becomes $\xi=\partial_r$. Thus, we only need to prove that $N$ is actually an algebraic Ricci soliton. The Hessian of the density function takes the form
\begin{equation}\label{eq:hesvhesr}
v^{-1}\Hes_v=L^2\,dr\otimes dr+L\Hes_r,
\end{equation}
so for $X,Y\in TN$,
\begin{equation}\label{eq:hesv}
\begin{array}{rcl}
v^{-1}\Hes_v(\xi,\xi)&=&L^2,\\
\noalign{\medskip}
v^{-1}\Hes_v(\xi,X)&=&0,\\
\noalign{\medskip}
v^{-1}\Hes_v(X,Y)&=&L\Hes_r(X,Y)=L\,g(TX,Y).
\end{array}
\end{equation}
Moreover, since $q=\frac1m(\rho-\lambda g)$ is divergence-free and invariant under a transitive group of isometries and $r$ is a distance function, it follows from \cite[Proposition~5.6]{Petersen} that $\Hes_r$ is also invariant, hence both $\|\Hes_r\|^2$ and $\Delta r$ are constant, and $\|\Hes_r\|^2=L\Delta r$. In terms of the shape operator $T$, we have $\|\Hes_r\|^2=\tr T^2$, while $\Delta r=\tr T$, and consequently
\begin{equation}\label{eq:trtsqt}
\tr(T^2)=L\tr(T).
\end{equation}
Now, the Bochner formula $\diver \Hes_ r=d(\Delta r)+\rho(\nabla r,-)$ yields $\rho(\xi,\xi)=\diver \Hes_ r(\xi)$. Let $h=\Hes_ r$ and let $\{e_i\}$ be an orthonormal frame. Then
\[
\begin{aligned}
\diver h(\xi)&=(\nabla_{e_i}h)(e_i,\xi)
=e_i\big(h(e_i,\xi)\big)-h(\nabla_{e_i}e_i,\xi)-h(e_i,\nabla_{e_i}\xi)\\
&=-g(\nabla_{e_i}\xi,\nabla_{e_i}\xi)=-g(Te_i,Te_i)=-\tr(T^2),
\end{aligned}
\]
where the first two terms vanish because $h(-,\xi)=0$. Thus, $\rho(\xi,\xi)=-\tr(T^2)$ and the qE equation~\eqref{eq:GqEv} and Equation~\eqref{eq:hesv} yield
$vL^2=\Hes_ v(\xi,\xi)=\frac{v}{m}\big(\rho(\xi,\xi)-\lambda\big)$,
so
\begin{equation}\label{eq:lambdaTL}
mL^2=-\tr(T^2)-\lambda
\iff
\lambda=-\tr(T^2)-mL^2<0, \quad\text{since } m>0.
\end{equation}
Now, normalize the derivation $D$ of the one-dimensional extension (see Section~\ref{subsec:one-dim-ext}) so that $\xi=\partial_r$ acts as $\alpha D$ with $\alpha=L/\lambda$, and let $S$, $A$ be the symmetric and skew-symmetric parts of $\operatorname{pr}\circ D|_{\mathfrak{p}}$. From \cite[Proposition 2.7]{He-Petersen-Wylie}, we know that the shape operator is related to $D$ through the formula $T=-\alpha S$.

Substituting this into \eqref{eq:trtsqt},
\[
\alpha^2\tr(S^2)=-L\alpha\tr(S)=-\lambda\alpha^2\tr(S) \quad \Longrightarrow \quad \tr(S^2)=-\lambda\tr(S),
\]
which then transforms Equation~\eqref{eq:lambdaTL} into
\[
\lambda=\lambda\alpha^2\big(\tr(S)-m\lambda\big).
\]
Since $\lambda\neq0$, it follows that
\[
\alpha^2=\frac{1}{\tr(S)-m\lambda}.
\]
From \cite[Lemma 2.9]{He-Petersen-Wylie},  $\rho(X,\xi) = -\alpha (\diver_N S)(X)$. On the other hand, from the qE equation~\eqref{eq:GqEv}, $\rho(X,\xi)=0$. Thus $\diver_N S=0$. The same lemma also yields, for the restriction of the Ricci operator $\Ric$ of $M$ to vectors tangent to $N$,
\[
\restr{\Ric}{TN}=\Ric_N-(\alpha^2\tr S)\,S-\alpha^2[S,A].
\]
Finally, using the qE equation~\eqref{eq:GqEv} again,
\[
\begin{array}{rcl}
\restr{\Ric}{TN}&=&m\,v^{-1}\restr{\h_ v}{TN}+\lambda \Id=mL\,T+\lambda \Id\\
\noalign{\medskip}
&=&\lambda \Id+m\alpha\lambda(-\alpha S)=\lambda \Id-m\alpha^2\lambda S,
\end{array}
\]
and combining both expressions,
\[
\begin{array}{rcl}
\Ric_N&=&\lambda \Id-m\alpha^2\lambda S+(\alpha^2\tr S)\,S+\alpha^2[S,A]\\ 
\noalign{\medskip}
&=&\lambda \Id+S+\alpha^2[S,A].
\end{array}
\]

Once the conditions
\[
\begin{cases}
\Ric_N=\lambda \Id+S+\alpha^2[S,A], \qquad \alpha^2=\frac{1}{\tr S-m\lambda}, \bigskip \\

\diver_N S=0, \qquad \tr(S^2)=-\lambda\tr(S),\\[2pt]
\end{cases}
\]
are met, the fact that the one-dimensional extension is actually an extension of an algebraic Ricci soliton (sufficing to show that $[S,A]=0$) follows verbatim from Lafuente's work \cite[Section 3]{Lafuente-Warped}, since the arguments presented work for any $m>0$. 
\end{proof}

\begin{remark}
In \cite{Lafuente-Warped}, the definition of a quasi-Einstein manifold in the case $m=1$ includes the additional assumption $\Delta v=-\lambda v$. In this setting, this condition is automatic: since $\frac{1}{v}\Delta v=L^2+L\tr T$ and $\|\nabla v\|^2=L^2v^2$, the identities in the proof above give
\[
v\Delta v+(m-1)\|\nabla v\|^2+\lambda v^2=v^2\left(mL^2+L\tr T+\lambda\right)=v^2\left(L\tr T-\tr T^2\right)=0,
\]
which for $m=1$ reads $\Delta v=-\lambda v$.
\end{remark}

\section{Main results}\label{sect:proofs}

In order to understand the underlying structure of solutions to the generalized quasi-Einstein equation~\eqref{eq:GqEv}, we need to know both the geometry of the underlying manifolds and also the forms of the functions satisfying it. Thus, we begin by analyzing the geometry of a homogeneous manifold admitting such a structure. These structures turn out to be very restricted in the {\it proper} case, i.e., when the quasi-Einstein function $\lambda$ of \eqref{eq:GqEv} is non-constant.

\begin{lemma}\label{le:properGqE}
    Let $(M,g,f,m)$ be a homogeneous proper generalized quasi-Einstein manifold. Then $(M,g)$ has constant sectional curvature. 
\end{lemma}
  \begin{proof}
Since $\Hes_v=\frac{v}{m}\left(\rho-\lambda g\right)$, the trace-free equation
\[
\overset{\circ}{\Hes_v}=\frac{v}{m} \overset{\circ}{\rho}
\]
also holds. $v$ is a non-constant solution and the symmetric tensor $q=\frac{\rho}m$ is invariant under the isometry group of $(M,g)$, so $v$ belongs to
\[
    \overset{\circ}{W}=\left\{w\in\mathcal{C}^\infty(M):\overset{\circ}{\Hes_w}=\frac{w}{m} \overset{\circ}{\rho}\right\}.
\]
We will firstly show that $(M,g)$ is locally conformally flat. If it is not, by Theorem~\ref{th:Petersen-loc-conf-flat}, we have that $\overset{\circ}{W}=W(q')$ for $q'=\frac{1}m\left(\rho-\alpha g\right)$, with $\alpha\in\mathbb{R}$. Then, $v$ is simultaneously a solution of the GqE equation and of the qE equation for some $\alpha\in\mathbb{R}$, so
\[
\frac{1}m\left(\rho-\lambda g\right)=\frac{1}m\left(\rho-\alpha g\right),
\]
from where $\lambda=\alpha\in\mathbb{R}$, which contradicts the assumption that $\lambda$ is non-constant. Hence, we conclude that $(M,g)$ is locally conformally flat.

By Theorem~\ref{th:Hu-Li-Zhai}~(1), if $m\neq 1$, $(M,g)$ is also Einstein and the result follows. If $m= 1$, notice that local conformal flatness implies that the Schouten tensor is Codazzi. Moreover, since the scalar curvature is constant, the Ricci tensor is Codazzi too. Hence, by Theorem~\ref{th:Hu-Li-Zhai}~(2), $(M,g)$ is Einstein, and the result also follows in this case.
  \end{proof}

By the previous lemma, any homogeneous manifold admitting a proper GqE structure has constant sectional curvature. In particular, $\rho=\frac \tau n g$ and the GqE equation becomes
\begin{equation}\label{eq:obata1}
\Hes_v=\frac{v}{m}\left(\frac{\tau}{n}-\lambda\right) g,
\end{equation}
which is a generalized Obata equation. The following lemma analyzes how the Einstein character of our solution actually fixes the value of the function $\lambda$, giving rise to weighted Einstein manifolds.

\begin{lemma}\label{le:GqEimpliesWE} 
    Let $(M^n,g,f,m)$ be an Einstein generalized quasi-Einstein manifold. Then
    \begin{equation}\label{eq:Obata-special}
        \Hes_v=\Big(-\frac{\tau}{n(n-1)}\,v+\kappa\Big)g
    \end{equation}
    for some $\kappa\in\mathbb{R}$, and there exists $\mu\in\mathbb{R}$ such that $(M,g,f,m,\mu)$ is a weighted Einstein SMMS with $P_f^m=\frac{\tau}{2n(n-1)}g$ and scale $\kappa$.
\end{lemma}
\begin{proof} Since the generalized Obata equation~\eqref{eq:obata1} is satisfied, the trace-free equation $\Hes_v=\frac{\Delta v}{n} g$ holds. Thus, the Bochner formula $\diver\Hes_v=d(\Delta v)+\rho(\nabla v,-)$ gives $d\frac{\Delta v}{n}=d\Delta v+\frac{\tau}{n}\,dv$, that is, $(n-1)\,d\Delta v=-\tau dv$. Since $M$ is connected, there exists $\kappa\in\mathbb{R}$ such that
    \begin{equation}\label{eq:Obata-special2}
        \Hes_v=\left(-a v+\kappa\right) g,\qquad a=\frac{\tau}{n(n-1)},
    \end{equation}
(cf. \cite{Barros-Ribeiro}, see also \cite{Brinkmann,Kuhnel}). Moreover, we have, from \cite[Lemma 2]{Kuhnel}, that $\|\nabla v\|^2=-\frac{\tau}{n(n-1)}v^2+2\kappa v+c$ for some $c\in \R$. By contracting the Hessian equation we also obtain that $\Delta v=-\frac{\tau}{n-1}v+n \kappa$. Now, we compute the weighted scalar curvature from \eqref{eq:tauweightedv}:
\[
\begin{array}{rcl}
\tau^m_f&=&\tau-2mv^{-1}(-\frac{\tau}{n-1}v+n \kappa)+m(m-1)v^{-2}(\mu+\frac{\tau}{n(n-1)}v^2-2\kappa v-c)\\
\noalign{\bigskip}
&=&\left(\frac{(m+n)(m+n-1)}{n(n-1)}\right)\tau-2m \kappa\frac{m+n-1}{v}+m(m-1)\frac{\mu-c}{v^2},
\end{array}
\]
and the Bakry-\'Emery Ricci tensor:
\[
\rho^m_f=\frac{\tau}{n} g-\frac{m}{v} \left(-\frac{\tau}{n(n-1)} v+\kappa\right) g=\left(\frac{m+n-1}{n(n-1)}\tau-\frac{m\kappa}{v}\right)g.
\]
Therefore,
\[
J^m_f=\frac{\tau^m_f}{2(m+n-1)}=\frac{m+n}{2n(n-1)}\,\tau-\frac{m\kappa}{v}+\frac{m(m-1)}{2(m+n-1)}\,\frac{\mu-c}{v^2},
\]
and the weighted Schouten tensor satisfies
\[
(m+n-2)P^m_f=\rho^m_f-J^m_f\,g=\frac{m+n-2}{2n(n-1)}\,\tau\, g-\frac{m(m-1)}{2(m+n-1)}\,\frac{\mu-c}{v^2}\,g.
\]
Hence, if $m=1$ or $\mu=c$, the weighted Schouten tensor satisfies $P^m_f=\frac{\tau }{2 n(n-1)}g$, so $(M,g,f,m,\mu)$ ($(M,g,f,1)$ if $m=1$) is weighted Einstein. Moreover, in this case $J_f^m=(m+n)\frac{\tau}{2n(n-1)}-\frac{m\kappa}{v}$, so by Lemma~\ref{le:Case-scale} the constant $\kappa$ in \eqref{eq:Obata-special2} is precisely the scale of $(M,g,f,m,\mu)$.
\end{proof}

\begin{remark}
   Equation~\eqref{eq:Obata-special} is a special type of generalized Obata equation, which has been extensively analyzed in the literature. Indeed, the geometry of manifolds admitting complete solutions of such an equation was already studied in \cite{Tashiro}. Moreover, solutions of \eqref{eq:Obata-special} provide conformal changes between Einstein metrics (see \cite{Brinkmann,Kuhnel}). 
\end{remark}

\medskip

\noindent {\it Proof of Theorem~\ref{th:main}.}
Let $(M,g,f,m)$ be a homogeneous proper generalized quasi-Einstein manifold. Then, by Lemma~\ref{le:properGqE}, $(M,g)$ is Einstein, so by Lemma~\ref{le:GqEimpliesWE}, there exists $\mu\in\mathbb{R}$ such that $(M^n,g,f,m,\mu)$ is weighted Einstein, i.e. such that $P_f^m=\frac{\tau}{2n(n-1)} g$.  Moreover, the density $v=e^{-\frac{f}{m}}$ satisfies the generalized Obata equation $\Hes_v=\left(-\frac{\tau}{n(n-1)} v+\kappa\right)g$. We analyze cases depending on the sign of $\tau$. 
\begin{itemize}
\setlength\itemsep{0.5em}
    \item If $\tau>0$, it follows from \cite{Obata,Tashiro} that $(M,g)$ is isometric to the standard sphere of radius $\sqrt{\frac{n(n-1)}{\tau}}$. By writing the round metric as a warped product of the form $g=dt^2+\varphi(t)^2 g_{\mathbb{S}^{n-1}}$, we see that the form of the density function and the value of $\mu$ correspond to those of the $m$-weighted $n$-sphere (see \cite{Brozos-Mojon-JMPA} for details).

    \item If $\tau=0$, it follows (see \cite{Kuhnel,Tashiro}) that $(M,g)$ is isometric to the Euclidean space. Using spherical coordinates on the warped product $g=dt^2+\varphi(t)^2 g_{\mathbb{S}^{n-1}}$, the expression for the density function and the value of $\mu$ correspond to those of the $m$-weighted $n$-Euclidean space as in \cite{Brozos-Mojon-JMPA}.

    \item If $\tau<0$, then there are two possibilities. If the solution $v$ has a critical point, then $(M,g)$ is isometric to the hyperbolic space, whereas if $v$ has no critical points, since $v>0$, $(M,g)$ is isometric to a warped product $(\mathbb{R}\times N,dt^2\oplus e^{2st} g_N)$, where $s=\sqrt{-\frac{\tau}{n(n-1)}}$ and $(N,g_N)$ is Ricci-flat (see \cite{Kuhnel,Wu-Ye-Obata}). The first case corresponds to the cosine $m$-weighted $n$-hyperbolic space, whereas the second one corresponds to Example~\ref{ex:WSF4}.  Now, $(M,g)$ has constant sectional curvature $\frac{\tau}{n(n-1)}$, while the sectional curvature of a plane tangent to $N$ is $\frac{ c_N}{e^{2st}}+\frac{\tau}{n(n-1)}$, where $ c_N$ is the sectional curvature of $(N,g_N)$ (see \cite{Oneill} for the curvature formulas for warped products). Hence $(N,g_N)$ is flat. Finally, $(M,g)$ is simply connected, since it is homogeneous with constant negative sectional curvature \cite{Wolf}. Therefore, $N=\R^{n-1}$ and the latter case corresponds to the exponential $m$-weighted $n$-hyperbolic space.
 
\end{itemize}

In any of the aforementioned three cases, a homogeneous proper generalized quasi-Einstein manifold is one of the weighted space forms of Theorem~\ref{th:main}~(1). This settles the proper case.

Assume now that $(M,g,f,m)$ is quasi-Einstein, i.e., that the function $\lambda$ in \eqref{eq:GqEv} is a constant. Then $v>0$ is in $W(q)$ for the invariant tensor $q=\frac{1}{m}(\rho-\lambda g)$. Thus, by \cite[Theorem~5.5]{Petersen}, $(M,g)$ must be isometric to one of the following:
\begin{itemize}

\setlength\itemsep{0.5em}
    \item A space of constant sectional curvature. In this case, the argument above applies and $(M,g,f,m,\mu)$ is a weighted space form for some $\mu \in \R$. In particular, the only quasi-Einstein, non-trivial weighted space forms are the cosine and exponential $m$-weighted $n$-hyperbolic spaces with $\kappa=0$.

    \item The direct product $(B\times F,g_B\oplus g_F)$, where $(B,g_B)$ has constant sectional curvature and $v$ is a function on $B$. Now, if $k=\dim B> 1$, we combine Lemma~\ref{le:direct-product-nonconstant} with the argument above on $B$ to find that $B$ is either a cosine or exponential $m$-weighted $k$-hyperbolic space which is also quasi-Einstein ($\kappa=0$), and $F$ is Einstein. Note that, if $\dim B=2$, the factor $N$ in Example~\ref{ex:WSF4} is one-dimensional, so it is automatically flat and the sectional curvature argument is not needed. Moreover, $\lambda$ is the Einstein constant of $F$ and the quasi-Einstein constant of $B$. 
    
     Now we will construct the presentation of the manifold as a one-dimen\-sional extension. Let $B=\mathbb{H}^k( c)$, and write $g_B=dt^2+e^{2Lt}g_{\mathbb{R}^{k-1}}$, where $L=\sqrt{- c}$, so that $\lambda=-(m+k-1)L^2$. Let $\mathfrak{h}_F$ be the Lie algebra of a transitive group of isometries of $F$, and let $D=-\lambda\Id\oplus 0$, which is a derivation of $\mathbb{R}^{k-1}\oplus\mathfrak{h}_F$ vanishing on $\mathfrak{h}_F$. The vector fields $\xi=\partial_t$ and $e_i=e^{-Lt}\partial_{x_i}$ form a left-invariant orthonormal frame of $\mathbb{H}^k$, viewed as the solvable group $\mathbb{R}^{k-1}\rtimes\mathbb{R}$, and $[\xi,e_i]=-L\,e_i$. Hence $\operatorname{ad}_\xi=-L\Id\oplus 0=\alpha D$ with $\alpha=\frac{L}{\lambda}$, so $(M,g)$ is the one-dimensional extension of $N=\mathbb{R}^{k-1}\times F$ by $D$ and $\alpha$. Moreover, $N$ is an algebraic Ricci soliton with the same derivation, since $\Ric_N=0\oplus\lambda\Id=\lambda\Id+ \operatorname{pr}\circ D|_{\mathfrak p}$.
      
    On the other hand, if $\dim B=1$, the quasi-Einstein equation becomes $v''=-\frac{\lambda}{m}v$, which admits positive non-constant solutions only if $\lambda<0$. Such solutions are of exponential type, hence not periodic, and thus $B=\mathbb{R}$. The Einstein constant of $F$ is also $\lambda$ in this case. Then $(M,g)$ is trivially a one-dimensional extension of an algebraic Ricci soliton (it extends the Einstein manifold $F$ by the derivation $D=0$).

    \item A quotient $(H\times\mathbb{R})/\pi_1(M)$ of the product of a homogeneous space and $\mathbb{R}$, where $W(q)=\{w:\mathbb{R}\to\mathbb{R}\mid w''=\theta w\}$ becomes a space of real functions which are invariant under a non-trivial cyclic group of translations. Since $q$ is invariant under a transitive group of isometries, $\theta$ is constant, and it must be negative, since all the functions in $W(q)$ are periodic. However, this cannot occur in our setting, since every non-zero solution of $w''=\theta w$ with $\theta<0$ has zeros, while $v>0$.

\item  A one-dimensional extension.
If $g$ is Einstein, then $q=\frac1m(\rho-\lambda g)$ is a constant
multiple of $g$, hence Codazzi, and we are in one of the preceding
cases by \cite[Theorem~5.7]{Petersen}. We may therefore assume that
$g$ is not Einstein.

Suppose first that $\dim W(q)=k+1\geq 2$. Since $v>0$ belongs to
$W(q)$, \cite[Proposition~6.5]{HPW-rigidity} gives a global warped
product $M=B\times_u F$. As observed in the proof of
\cite[Theorem~5.5]{Petersen}, the isometry group preserves this
splitting, so we can apply \cite[Lemma~5.4]{Petersen}. If $u$ is constant, we are in the
product case already considered. Otherwise,
 $F=\mathbb{R}^k$, $u=be^{ar}$
for some $b>0$ and $a\ne0$, and  $
g=dr^2+g_r+u^2g_{\mathbb{R}^k} 
$. The elements of $W(q)$ are
precisely the products of $u$ with affine functions on $\mathbb{R}^k$.
Thus
\[
W(q)=\left\{e^{ar}(\langle c,y\rangle+d)
       : c\in\mathbb{R}^k,\ d\in\mathbb{R}\right\},
\]
where $y\in\mathbb{R}^k$ is the fiber coordinate. Such a solution
is positive precisely when $c=0$ and $d>0$. It follows that every positive solution is a multiple of $v$.
The same conclusion holds when $\dim W(q)=1$. Since $v\circ\varphi$
is a positive solution for every isometry $\varphi$, we have
$v\circ\varphi=c_\varphi v$ for some $c_\varphi>0$.
Lemma~\ref{le:HPW-all-m} now shows that $(M,g)$ is a one-dimensional
extension of an algebraic Ricci soliton.
\end{itemize}

Note that in all of the previous four cases, $(M,g)$ falls into one of the two items of Theorem~\ref{th:main}, which settles the quasi-Einstein case. \qed

\begin{remark}
     The positivity of the density function $v$ is an essential condition in our discussion of Theorem~\ref{th:main}. Indeed, if we allow for solutions changing sign, there exist one-dimensional extensions which do not lie in cases (1)-(3) of \cite[Theorem~5.5]{Petersen} admitting solutions for which Lemma~\ref{le:HPW-all-m} does not apply. Take, for example,  $\mathfrak{n}=\mathfrak{heis}_3\oplus\mathbb{R}$, with orthonormal basis $\{e_1,e_2,e_3,e_4\}$ and $[e_1,e_2]=e_3$ the only non-vanishing Lie bracket. Its Ricci operator is
\[
\Ric_N=\operatorname{diag}\left(-\tfrac12,-\tfrac12,\tfrac12,0\right)=\lambda\Id+D,
\]
with $\lambda=-\frac32$ and $D=\operatorname{diag}\left(1,1,2,\frac32\right)\in\operatorname{Der}(\mathfrak{n})$, so the corresponding nilpotent Lie group $N$ is an algebraic Ricci soliton. Let $(M^5,g)$ be its one-dimensional extension by $D$ and $\alpha=\frac{2}{\sqrt{22+6m}}$. Then $v=e^{\lambda\alpha r}$ satisfies the quasi-Einstein equation \eqref{eq:GqEv} with $\lambda=-\frac32$. Moreover, $g=dr^2+g_r+v^2dz^2$, where $z$ is the coordinate along $e_4$, so that $(M,g)=B\times_v\mathbb{R}$, where $B$ is the four-dimensional solvmanifold obtained as the one-dimensional extension of the Heisenberg nilsoliton $\mathfrak{heis}_3$ by $\widetilde D=\operatorname{diag}(1,1,2)$ and $\alpha$. A direct computation shows that
\[\
W(q)=\left\{e^{\lambda\alpha r}(cz+d)\colon c,d\in\mathbb{R}\right\},
\]
 so solutions with $c\neq0$, which change sign, are not rescaled by the isometries of $(M,g)$, and Lemma~\ref{le:HPW-all-m} does not apply to them. 
 
 Finally, the sectional curvature of the plane spanned by $e_4$ and a unit vector $X=x_0\xi+x_1e_1+x_2e_2+x_3e_3$ is
\[
-\frac{9x_0^2+6x_1^2+6x_2^2+12x_3^2}{22+6m}<0, 
\]
so $(M,g)$ does not have constant sectional curvature. Moreover, in a non-trivial (Riemannian) direct product, every vector lies in a plane of zero sectional curvature, so $(M,g)$ is not locally a direct product.
\end{remark}

\subsection{The three-dimensional case}

As a final remark we will show that, by leveraging Theorem~\ref{th:main}, we can derive versions of results in previous works (see \cite[Corollary 3.1]{HuLi2018} and \cite[Theorem 2]{Barros-Ribeiro-Silva}, and also the homogeneous examples of \cite[Theorem 1.3]{He-Petersen-Wylie_AJM}) for three-dimensional GqE manifolds, for all $m>0$, in a very concise manner.

\begin{corollary}\label{thm:homog-GqE-3d}
Let $(M,g,f=-m\log v,m)$ be a three-dimensional homogeneous generalized quasi-Einstein manifold, as in \eqref{eq:GqEv}. Then either
\begin{enumerate}
\item $(M,g,f,m,\mu)$ is, for some $\mu\in\mathbb{R}$, one of the weighted space forms
described in Section~\ref{sec:wsf}; or
\item $(M,g)$ is isometric to
$\mathbb R\times\mathbb H^2(c)$, where $c<0$, and
\[
    \lambda=c,
    \qquad
    v(t,x)=ae^{st}+be^{-st},
    \qquad
    s=\sqrt{-\frac{c}{m}},
\]
with $a,b\geq0$ and $a+b>0$.
\end{enumerate}
\end{corollary} 
\begin{proof}

Assume that $(M,g)$ is Einstein. In dimension three, an Einstein metric has constant sectional curvature. Hence, the proof of Theorem~\ref{th:main} shows that $(M,g,f,m,\mu)$ is, for some $\mu\in\mathbb{R}$, one of the weighted space forms of Section~\ref{sec:wsf}.

Let us now suppose that $g$ is not Einstein. By Theorem~\ref{th:main}, $\lambda$ is constant and $(M,g)$ is a one-dimensional extension of an algebraic Ricci soliton $(N,h)$. With the conventions established above,
\[
    \operatorname{Ric}_N=\lambda \Id+D,\qquad
    \operatorname{tr}(D^2)=-\lambda\operatorname{tr}D,
    \qquad
    \alpha^2=\frac{1}{\operatorname{tr}D-m\lambda},
    \qquad \lambda<0,
\]
where $D$ denotes the induced symmetric endomorphism of $TN$. Since $(N,h)$ is of dimension 2 and homogeneous, it has constant Gaussian curvature $\sigma$. Thus $\Ric_N = \sigma \Id$, and $D=(\sigma-\lambda)\Id$. The trace identity yields
\[
    2(\sigma-\lambda)^2= -2\lambda(\sigma-\lambda).
\]
Then $\sigma=\lambda$ or $\sigma=0$. If $\sigma=0$, then $D=-\lambda \Id$. Thus $(N,h)$ is flat and the shape operator is $T=-\alpha D = \lambda\alpha \Id$, so $(M,g)$ has constant negative sectional curvature, which contradicts the assumption that $g$ is not Einstein.

Thus, $\sigma = \lambda <0$, $D=0$, $T=0$ and $M=\R \times N$. Therefore, recalling that hyperbolic spaces admit no non-trivial homogeneous quotients \cite[Theorem 2.7.1]{Wolf}, we have that $(M,g)$ is globally isometric to $(\R \times \mathbb{H}^2(\lambda), dt^2\oplus g_\mathbb{H}^{\lambda})$. 

From the GqE equation \eqref{eq:GqEv}, we obtain that, fixing $t$ and writing $w=v(t,-)$, $\Hes_ w^\mathbb{H}=0$, thus $\nabla^\mathbb{H} w$ is parallel, and therefore $\nabla^\mathbb{H} w=0$. We then conclude that $v$ depends only on $t$. The remaining equation is 
\[
    v''=-\frac{\lambda}{m}v,
\]
whose global positive solutions are precisely the ones given in the statement.
\end{proof}

\begingroup
\sloppy

\section*{Acknowledgements}
The research was partially supported by project PID2025-175773NB-I00 funded by MICIU/AEI/10.13039/501100011033 and by FEDER, UE.
The research of ACF was also financed by Portuguese Funds through FCT (Fundação para a Ciência e a Tecnologia, I.P.) within the Project UID/00013/2025
(\url{https://doi.org/10.54499/UID/00013/2025}). 
The research of DMA was also financed by project
ED431C 2023/31 (Xunta de Galicia, Spain).
\endgroup

\bigskip

\noindent \textbf{AI disclosure statement:} Artificial Intelligence (AI) tools were used exclusively for the purposes of typesetting, grammar and spelling checks and bibliographic consistency. All content is the creation of the named authors, who are collectively responsible for the entire work.

\bigskip


\end{document}